\documentclass[10pt]{article}
\usepackage[utf8]{inputenc}

\usepackage{amssymb,amsthm,amsmath}
\usepackage{mathrsfs}
\usepackage{enumerate}
\usepackage[scr=boondox]{mathalpha}
\usepackage{graphicx,xcolor}
\usepackage{setspace}
\usepackage[hidelinks]{hyperref}

\newcommand{\dd}{\mathrm{d}}
\newcommand{\E}{\mathbb{E}}

\newcommand{\1}{\textbf{1}}
\newcommand{\R}{\mathbb{R}}
\newcommand{\C}{\mathbb{C}}

\newcommand{\sI}{\mathscr{I}}

\newcommand{\kk}{\mathscr{k}}

\newcommand{\scal}[2]{\left\langle #1, #2 \right\rangle}

\newcommand{\ee}{\mathrm{e}}

\DeclareMathOperator{\vol}{vol}
\DeclareMathOperator{\proj}{P}

\newtheorem{theorem}{Theorem}
\newtheorem{lemma}[theorem]{Lemma}

\theoremstyle{remark}
\newtheorem{remark}[theorem]{Remark}

\theoremstyle{definition}

\title{\vspace{-3em}
Quantitative stability of Vaaler–Meyer–Pajor extremal volume sections
}

\author{Colin Tang$^\dagger$ and Tomasz Tkocz$^\dagger$\footnote{Email: ttkocz@math.cmu.edu. 
Research supported in part by 
Simons Foundation International Travel Support for Mathematicians grant SFI-MPS-TSM-00025936.}
}

\date{\begin{normalsize}
\emph{$^\dagger$Department of Mathematical Sciences, Carnegie Mellon University, Pittsburgh, PA 15213, USA}
\end{normalsize}}

\begin{document}

\maketitle

\begin{abstract}
Vaaler's result (1979) asserts that the minimal volume section of the cube by  subspaces of a fixed dimension is attained at the canonical coordinate subspaces. Analogous extensions were obtained by Meyer and Pajor (1988) for $\ell_p$ spaces for $p \geq 1$, and extended to $0 < p < 1$ by Caetano (1992) and Barthe (1995). We develop quantitative global stability versions of these decades old sharp inequalities. Constants are dimension free.
\end{abstract}

\bigskip

\begin{footnotesize}

\end{footnotesize}

\bigskip

\section{Introduction}

In his landmark survey on the Brunn--Minkowski inequality, Gardner \cite[p.~360]{Gardner} writes: ``If inequalities are silver currency in mathematics, those that come along with precise equality conditions are gold.'' Taking this metaphor one step further, inequalities accompanied by quantitative stability estimates are thus, perhaps, diamonds? Such estimates relate the deficit in an inequality to the distance from its extremisers, answering the natural next question: if equality almost holds, how close must we be to an equality case?

The purpose of this work is to address this question for extremal volumes of central sections (by subspaces) of the cube and, more broadly, $\ell_p$-balls (minimal for $p > 2$ and maximal for $p < 2$). To fix the notation, we set
\[ 
B_p^n = \left\{x \in \R^n, \ \quad \|x\|_p \leq 1\right\}, \qquad \|x\|_p = \left(\sum_{j=1}^n |x_j|^p\right)^{1/p}
 \]
to be the unit ball in $\ell_p$ space on $\R^n$ equipped with the $p$-norm\footnote{As is customary, we call this the $p$-norm even though when $0<p<1$ this is not a norm.} $\|{\cdot}\|_p$, with the usual limiting extension to $p = \infty$, the cube case,
\[ 
B_\infty^n = [-1,1]^n, \qquad \|x\|_\infty = \max_{j \leq n} |x_j|.
 \]
Vaaler in his pioneering work \cite{Vaa} found minimal volume sections of the cube by subspaces of arbitrary \emph{fixed} dimension. The corresponding extremal inequalities for $\ell_p$-balls were established by Meyer and Pajor in \cite{MeyP} in the convex regime $1 \leq p \leq \infty$, and extended to $0 < p < 1$ by Caetano \cite{Caetano}. All of these results follow from a more general monotonicity result proved by Meyer and Pajor for $p \geq 1$ and extended by Barthe \cite{Barthe} to all $p > 0$: for every $0 \leq \kk \leq n$ and every $\kk$-dimensional subspace $H$ in $\R^n$, the function
\[
p \mapsto \frac{\vol_\kk(B_p^n \cap H)}{\vol_\kk(B_p^\kk)} 
\]
is nondecreasing on $(0, +\infty]$. Then, the comparison against the Euclidean ball all of whose sections of a fixed dimension are isometric yields
\begin{align}\label{eq:min-sec}
\vol_\kk(B_p^n \cap H) \geq \vol_\kk(B_p^\kk), \qquad & p \in [2,\infty], \\
\vol_\kk(B_p^n \cap H) \leq \vol_\kk(B_p^\kk), \qquad & p \in (0,2].\label{eq:max-sec}
\end{align}
For a comprehensive treatment of the development of these and further results, we refer to the survey \cite{NT-surv}, as well as to the plethora of papers following it, \cite{Ambrus, Ambrus-LaplacePolya, ENT-resil,
Jakimiuk-Konig, Konig-sections-projections, Konig, Pournin-shallow, Pournin-local, Pournin}. Given the speed of current developments however, we ought to mention several recent breakthroughs, offering very satisfying, and conclusive results, such as \cite{BE, Vu}, or new purely convexity-based approaches \cite{TT1, TT2} to the iconic result of Ball \cite{Ball-cube}.

Finally, we emphasise that dimension-free stability estimates for the extremal inequalities above were obtained for hyperplane sections in \cite{CNT}. Related stability results for other extremal section and projection problems appear in \cite{ENT-resil, GTW, Jakimiuk-Pandis, MR, MTTT, Vu}. This work can also be viewed as a stepping stone towards dimension-free stability for other extremal-section inequalities, such as Ball's upper bounds for volumes of sections of the cube in higher codimension \cite{Ball-sections}.

\section{Results}
For $0 \leq \kk \leq n$, let $\mathcal{Z}_{n, \kk}$ be the set of all $\kk$-dimensional coordinate subspaces in $\R^n$. For a $\kk$-dimensional subspace $H$ in $\R^n$, we let
\[ 
\delta(H) = \min_{E \in \mathcal{Z}_{n, \kk}} \left\|\proj_H - \proj_E\right\|_{HS}
 \] where $\proj_H,\proj_E$ denote the projections onto $H,E$ respectively, and $\|{\cdot}\|_{HS}$ is the Hilbert-Schmidt norm.

For future use, we immediately note that also, plainly,
\[ 
\delta(H) = \delta(H^\perp) = \min_{E \in \mathcal{Z}_{n, \kk}} \left\|\proj_{H^\perp} - \proj_{E^\perp}\right\|_{HS}.
 \]
With hindsight, this is a natural measure of closeness to the extremisers of the minimal/maximal volume sections.

For the regime $0 < p < 2$, we offer the following dimension-free global stability result. 

\begin{theorem}\label{thm:p<2}
Let $0 < p < 2$, $1 \leq \kk \leq n$. For every $\kk$-dimensional subspace $H$ in $\R^n$, we have
\begin{equation}\label{eq:p<2}
\frac{\vol_\kk(B_p^n \cap H)}{\vol_\kk(B_p^\kk)} \leq 1 - (1-\ee^{-1/2})\bigg(1-2^{1/2-1/p}\bigg)\min\{1, \delta(H)^p\}.
 \end{equation}
\end{theorem}

In the regime $2 < p \leq \infty$, we first record a local stability result. We adopt the usual convention that $1/\infty = 0$, when $p = \infty$.

\begin{theorem}\label{thm:p>2-loc}
Let $2 < p \leq \infty$, $1 \leq \kk \leq n$. For every $\kk$-dimensional subspace $H$ in $\R^n$ such that $\delta(H) < \sqrt{\frac{6-\pi}{6}\frac{p-2}{p}}$, we have
\begin{equation}\label{eq:loc}
\frac{\vol_\kk(B_p^n \cap H)}{\vol_\kk(B_p^\kk)} \geq 1 + \frac{6-\pi}{48}\frac{p-2}{p}\delta(H)^2.
 \end{equation}
\end{theorem}

This theorem is obtained by a single key insight of peakedness, driving Vaaler's argument, but applied only to a ``portion of coordinates'' (those already close to a canonical extremal subspace). Building upon this basic mechanism, a further analysis and a careful selection of coordinates accounting for all possible configurations lead to a global correction term.

\begin{theorem}\label{thm:p>2-glob}
Let $2 < p \leq \infty$, $1 \leq \kk \leq n$. For every $\kk$-dimensional subspace $H$ in $\R^n$, we have
\begin{equation}\label{eq:glob}
\frac{\vol_\kk(B_p^n \cap H)}{\vol_\kk(B_p^\kk)} \geq 1+\frac{1}{144}\frac{p-2}{p}\min\{1, \delta(H)^2\}.
\end{equation}
In the cube case $p = \infty$, the same bound holds with the better constant $\frac{1}{24}$ in place of $\frac{1}{144} = \lim_{p \to \infty}\frac{1}{144}\frac{p-2}{p}$.
\end{theorem}

The case $\kk=n$ is immediate in all three theorems, so we shall
assume from now on that $\kk < n$.

The proof of Theorem \ref{thm:p<2} takes significant advantage of better algebraic insight into the section function resulting from a certain determinantal formula (essentially due to the fact that the function $t \mapsto \exp(-t^{p/2})$ is completely monotone on $(0, +\infty)$ as long as $p < 2$). Therefore, we state and handle it separately. 

The proofs of Theorems \ref{thm:p>2-loc} and \ref{thm:p>2-glob} share as a common starting point a certain Gaussian-type estimate (going back to Vaaler's work). Once this bound has been established, the proof of Theorem \ref{thm:p>2-loc} becomes a short local application, whereas Theorem \ref{thm:p>2-glob} requires a complementary estimate and a global selection of coordinates.

\section{Background}

\subsection{A basic formula for sections}

Given $p > 0$, we define the $p$-generalised Gaussian functions
\begin{equation}\label{eq:phi_p}
\varphi_p(x) = \exp(-\beta_p|x|^p), \qquad \beta_p = (2\Gamma(1+1/p))^p.
 \end{equation}
These are probability density functions,
\[
 \int_{-\infty}^\infty \varphi_p = 1,
\]
normalised so that 
\[
\varphi_p(0) = 1,\] 
for all $p$. In particular, $\varphi_2(x) = \exp(-\pi x^2)$ is the centred Gaussian density with variance $\frac{1}{2\pi}$, and the limiting case $p \to \infty$ is understood as $\varphi_\infty(x) = \1_{[-\frac12, \frac12]}$ the uniform density on the unit-length symmetric interval. We denote
\[ 
\sigma_p = \sqrt{\int_{\R}|x|^2\varphi_p(x) \, \dd x } = \sqrt{\frac{\Gamma(1+3/p)}{12(\Gamma(1+1/p))^3}}.
 \]

Let $\zeta_1, \zeta_2, \dots$ be i.i.d. random variables, each distributed according to $\varphi_p$.

A starting point is the following basic formula for sections, deeply rooted in Vaaler's work \cite{Vaa} on cube sections and further extended by Meyer and Pajor to $\ell_p$-balls in \cite{MeyP}: for a $\kk$-dimensional subspace $H$ in $\R^n$, we have
\begin{equation}\label{eq:MP-formula}
\frac{\vol_\kk(B_p^n \cap H)}{\vol_\kk(B_p^\kk)} = \int_{H} \ee^{-\beta_p\|x\|_p^p} \, \dd x = \int_H \prod_{j=1}^n \varphi_p(x_j) \, \dd x =  f_{\proj_{H^\perp}(\zeta)}(0),
 \end{equation}
where $f_{\proj_{H^\perp}(\zeta)}(0)$ represents the value at the origin of the density of the random vector $\proj_{H^\perp}(\zeta)$, the orthogonal projection of the vector $\zeta = (\zeta_1, \dots, \zeta_n)$ onto $H^\perp$. Here the density is taken in its version continuous in a neighbourhood of the origin. For $p=\infty$, the integrand is understood as $\prod_{j=1}^n\varphi_\infty(x_j)$, the indicator of the unit-volume cube $[-\frac12,\frac12]^n$.

\subsection{Peakedness}

Vaaler unlocked his result employing the so-called peakedness, a notion developed by Kanter in \cite{Kanter}, designed as an efficient mechanism comparing mass of convex symmetric sets measured against even log-concave measures (we refer for instance to \cite{AGM} for the definition and basic properties).

For two Borel probability measures $\mu$ and $\nu$ on $\R^n$, we say that $\nu$ is \emph{more peaked} than $\mu$, denoted $\mu \preceq \nu$, if 
\[ 
\mu(K) \leq \nu(K), \qquad \text{for every symmetric convex set $K$ in $\R^n$}.
 \]
To clarify, whenever we say symmetric, we mean about the origin, that is $-K = K$.
Since the level sets $\{x \in \R^n, \ h(x) \geq t\}$, $t \geq 0$ of an arbitrary even log-concave function $h$ are symmetric convex, the standard layer-cake decomposition shows that the formally stronger property
\[ 
\int h \, \dd \mu \leq \int h \, \dd \nu \qquad \text{for every even log-concave test function $h$ on $\R^n$}
 \]
is equivalent to $\mu \preceq \nu$.

When $\mu, \nu$ have densities (against Lebesgue measure), say $f, g$, respectively, then we also write 
\[ 
f \preceq g, \qquad \textbf{meaning } \mu \preceq \nu
 \]
and say that $g$ is more peaked than $f$. Similarly, in a probabilistic framework, for random vectors $X$, $Y$ in $\R^n$, we say $X \preceq Y$, $Y$ is more peaked than $X$, if that comparison holds for their laws.

When specialised to the even log-concave measures, the peakedness tensorises, hence its efficacy. Concretely, Kanter showed that for two pairs of \emph{even log-concave} Borel probability measures $\mu_1, \nu_1$ and $\mu_2, \nu_2$,
\[ 
\mu_1 \preceq \nu_1, \ \mu_2 \preceq \nu_2 \qquad \text{imply} \qquad \mu_1 \otimes \mu_2 \preceq \nu_1 \otimes \nu_2,
 \]
the latter peakedness understood as for measures on $\R^{2n}$. 
As a result, we also have the comparison for convolutions on $\R^n$
\[ 
\mu_1 \star \mu_2 \preceq \nu_1 \star \nu_2,
 \]
as can be quickly seen by realising the convolutions as the push-forward of the products by a relevant linear map preserving convexity, see Corollaries 3.2 and 3.3 in \cite{Kanter}. 

For us, it will be crucial to record a simple consequence for log-concave measures with densities: under the same assumptions, if $\mu_j$ has density $f_j$ and $\nu_j$ has density $g_j$ on $\R^n$, $j = 1, 2$, then
\[ 
(f_1 \star f_2) (0) \leq (g_1 \star g_2) (0).
 \]

\subsection{Auxiliary lemmata}

We collect here several lemmas of rather technical nature. We begin with an estimate for a certain normalising constant in the ensuing calculations.

\begin{lemma}\label{lm:const-cp}
The function
\[
(2, +\infty) \ni p \mapsto c_p = \frac{\pi}{6}\frac{\Gamma(1+3/p)}{\Gamma(1+1/p)^3}
\]
is strictly decreasing with $\lim_{p \downarrow 2} c_p = 1$ and $\lim_{p \uparrow +\infty} c_p = \pi/6$. Moreover, 
\[ 
1-c_p > (1-\pi/6)\frac{p-2}{p}, \qquad p > 2.
 \]
\end{lemma}
\begin{proof}
For convenience, we let
\[
F(x)=\frac{\pi}{6}
\frac{\Gamma(1+3x)}{\Gamma(1+x)^3},
\qquad 0\leq x\leq \frac12,
\]
so that $c_p = F(1/p)$. We employ the usual notation $\psi=(\log\Gamma)'$ for the
Digamma function and $\psi_1=\psi'$ for the trigamma function which admits the series representation
\[
\psi_1(z)=\sum_{n=0}^{\infty}\frac{1}{(z+n)^2}.
\]
In particular, $\psi$ is strictly increasing on $(0,+\infty)$ (alternatively, $\Gamma$ is log-convex by H\"older's inequality).  Hence,
for every $x>0$,
\[
\frac{\dd}{\dd x}\log F(x)
 =3\psi(1+3x)-3\psi(1+x)>0.
\]
Therefore $F$ is strictly increasing on
$(0,1/2]$, equivalently $p\mapsto c_p$ is strictly decreasing on $(2,+\infty)$.

Now,
\[
\lim_{p\downarrow2}c_p=F\!\left(\frac12\right)
 =\frac{\pi}{6}
   \frac{\Gamma(5/2)}{\Gamma(3/2)^3} = 1,
\]
as well as,
\[
\lim_{p\uparrow+\infty}c_p=F(0)
 =\frac{\pi}{6}
   \frac{\Gamma(1)}{\Gamma(1)^3}
 =\frac{\pi}{6}.
\]

It remains to prove the stated lower bound for $1-c_p$.  We first
record, directly from the trigamma series, that,
\[
\frac1z<\psi_1(z)<\frac{1}{z-\frac12}, \qquad z > \frac12.
\]
Indeed, fix $z > \frac12$, and consider $u \mapsto (z+u)^{-2}$. Plainly,
\[
\psi_1(z)
 =\sum_{n=0}^{\infty}\frac{1}{(z+n)^2}
 >\sum_{n=0}^{\infty}\int_n^{n+1}\frac{\dd u}{(z+u)^2}
 =\int_0^{\infty}\frac{\dd u}{(z+u)^2}
 =\frac1z.
\]
On the other hand, Jensen's inequality gives
\[
\psi_1(z)
 =\sum_{n=0}^{\infty}\frac{1}{(z+n)^2} < \sum_{n=0}^\infty \int_{n-1/2}^{n+1/2}\frac{\dd u}{(z+u)^2} = \int_{-1/2}^{\infty}\frac{\dd u}{(z+u)^2}
 =\frac{1}{z-\frac12}.
\]
For $0\leq x\leq1/2$, the preceding
bounds imply
\[
3\psi_1(1+3x) >\frac{3}{1+3x} >\frac{1}{x+\frac12} >\psi_1(1+x).
\]
Consequently, 
\[
\frac{\dd^2}{\dd x^2}\log F(x) =9\psi_1(1+3x)-3\psi_1(1+x) >0,
\]
so $F$ is strictly log-convex, hence also strictly convex on $[0,1/2]$.  Thus, for
$0<x<1/2$,
\[
F(x) <(1-2x)F(0)+2xF\left(\frac12\right) =(1-2x)\frac{\pi}{6}+2x.
\]
It follows that
\[
1-F(x)
 >1-\left((1-2x)\frac{\pi}{6}+2x\right)
 =\left(1-\frac{\pi}{6}\right)(1-2x).
\]
Finally, substituting $x=1/p$ gives, for every $p>2$,
\[
1-c_p  >\left(1-\frac{\pi}{6}\right)\left(1-\frac{2}{p}\right) =\left(1-\frac{\pi}{6}\right)\frac{p-2}{p}.
\]
This proves the lemma.
\end{proof}

The next lemma will be useful for a reduction to the cube case in the global estimate of Theorem \ref{thm:p>2-glob}.

\begin{lemma}\label{lm:peaked-mix}
Let $p > 0$, and set
\[
 \rho_p=\frac{F_p(1/2)-F_2(1/2)}{1-F_2(1/2)}, \qquad F_p(t) = \int_{-t}^t \varphi_p(x) \, \dd x.
\]
Then, for $2 < p < \infty$, we have $0<\rho_p<1$ and
\[
 \varphi_p\succeq(1-\rho_p)\varphi_2+\rho_p\varphi_\infty.
\]
Moreover, $\rho_p$ is the largest mixing weight for which this
comparison holds, and
\begin{equation}\label{eq:rho-endpoint}
 \rho_p\geq
 \frac{\varphi_p(1/2)-\varphi_2(1/2)}{1-\varphi_2(1/2)}.
\end{equation}
\end{lemma}
\begin{proof}
Recall 
\[
\varphi_p(x) = \exp\Big({-\beta_p|x|^p}\Big),  \quad \beta_p = 2^p(\Gamma(1+\tfrac1p))^p.
\]
In particular, $\beta_2 = \pi$, $\varphi_2(x) = \exp(-\pi |x|^2)$. 
By the strict log-convexity of $\Gamma$,
\[
 \Gamma(1+1/p)^p
 <\Gamma(3/2)^2=\frac\pi4.
\]
Consequently, for $0< t \leq \frac12$,
\[
 \beta_pt^p = (2t)^p\Gamma(1+\tfrac1p)^p < (2t)^2\frac\pi4 = \pi t^2 = \beta_2t^2.
\]
As a result, 
\[
\varphi_p(t) > \varphi_2(t), \qquad 0 < |t| \leq \frac12,
\]
and $\rho_p > 0$. Since $F_p(\frac12) < F_p(\infty) = 1$, we also have that $\rho_p < 1$.

Denote the mixture density by
\[ 
g_p(x) = (1-\rho_p)\varphi_2(x) + \rho_p\varphi_\infty(x) = \begin{cases}  (1-\rho_p)\varphi_2(x) + \rho_p, & |x| \leq \frac12, \\ (1-\rho_p)\varphi_2(x), & |x| > \frac12.\end{cases}
 \]
Crucially, $\rho_p$ is defined so that
\begin{equation}\label{eq:def-motiv-rho}
\int_0^{1/2} (\varphi_p - g_p) = 0.
 \end{equation}
To establish the peakedness $\varphi_p \succeq g_p$, equivalently
\[ 
\int_0^t (g_p - \varphi_p) \leq 0, \qquad \text{for all}\quad t \geq 0,
 \]
it is natural to consider the sign pattern of the difference $g_p - \varphi_p$ on the positive half-line. Because of the exponential function, it will be more convenient to study the quantity $\frac{g_p}{\varphi_p} - 1$ with the equivalent sign pattern. After a change of variables $y = x^2$, we let,
\[ 
R(y) = \frac{g_p(\sqrt{y})}{\varphi_p(\sqrt{y})} - 1, \qquad y \geq 0.
 \]
First, for $0 \leq y \leq \frac14$,
\[ 
R(y) = (1-\rho_p)\exp\Big(\beta_py^{p/2}-\pi y\Big) + \rho_p\exp\Big(\beta_p y^{p/2}\Big) - 1.
 \]
Since $p > 2$, both exponents are strictly convex, so $R$ is strictly convex on $[0, \frac14]$. Moreover,
\[ 
R(0) = 0, \qquad R'(0) = -\pi(1-\rho_p) < 0.
 \]
By \eqref{eq:def-motiv-rho}, $R$ must be positive somewhere in $(0, \frac14)$. Consequently, $R$ changes sign from negative to positive exactly once on this interval. This immediately shows that
\[ 
\int_0^{t} (g_p - \varphi_p) \leq 0, \qquad 0 \leq t \leq \frac12.
 \]
Incidentally, we can deduce the endpoint estimate: we know $R(y) > 0$ at $y = \frac14$ which implies \eqref{eq:rho-endpoint}.


Now, for $y > \frac{1}{4}$,
\[ 
R(y) = (1-\rho_p)\exp\Big(\beta_py^{p/2}-\pi y\Big) - 1,
 \]
again, is strictly convex. We have,
\[ 
\lim_{y \to \frac14+} R(y) = (1-\rho_p)\exp\Big(\Gamma(1+1/p)^p - \pi/4\Big) - 1 < 0,
 \]
using $\Gamma(1+1/p)^p <\Gamma(3/2)^2$, $p > 2$, pointed out at the beginning of the proof. Since $R \to \infty$ as $y \to \infty$, $R$ must change its sign exactly once from negative to positive on $(\frac14, \infty)$. Therefore,
\[ 
\int_{0}^{t} (g_p - \varphi_p) = \int_{1/2}^{t} (g_p - \varphi_p)  \leq 0, \qquad t \geq \frac12,
 \]
since both are even probability densities and their masses agree on $[0, \frac12]$. This gives the desired peakedness.

Finally, any admissible mixing weight must be at most $\rho_p$ by evaluating the comparison on $[-\frac12,\frac12]$.
\end{proof}

We also record an explicit lower bound for the mixing weight. 

\begin{remark}\label{rem:rho}
The weight $\rho_p$ in Lemma \ref{lm:peaked-mix} satisfies
\[
 \rho_p\geq C\frac{p-2}{p} \qquad \text{with}
 \qquad
 C=\frac{\pi(2-\gamma-\log\pi)}{4(\ee^{\pi/4}-1)}
   =0.183011.. > \frac16,
\]
where $\gamma$ is Euler's constant.
\end{remark}

We shall use the concavity of $q \mapsto (\Gamma(1+q))^{1/q}$, $q > -1$ (probabilistically, of the moment map $q \mapsto \|\mathcal{E}\|_q$ of a standard exponential random variable $\mathcal{E}$). S\'andor in \cite{Sandor} proved this for $q \geq 7$ (using rather direct derivative estimates). The concavity on the entire range $q > -1$ in fact follows from the stronger Stieltjes-transform
result of Alzer and Berg, Theorem 3.2 in \cite{AlzerBerg}, who prove that the map is a Pick function using the representation of its logarithm from \cite{BergPedersen}, and then use complex-analytic characterisation of Stieltjes transforms. We give a short real-variable proof for completeness.

\begin{lemma}\label{lm:Gamma-conc}
The function
\[ 
h(q) = (\Gamma(1+q))^{1/q}, \qquad q > -1
 \]
(its continuous extension with $h(0) = \ee^{-\gamma}$) is concave on $(-1, \infty)$.
\end{lemma}
\begin{proof}
Set
\[
 g(q)=\log h(q)=\int_0^1\psi(1+uq)\,\dd u.
\]
The standard trigamma series, followed by the substitution $t=n/u$, gives
\begin{align*}
 g'(x) =\sum_{n=1}^\infty\int_0^1\frac{u}{(n+ux)^2}\,\dd u
 =\sum_{n=1}^\infty\int_n^\infty \frac{\dd t}{t(t+x)^2} =\int_1^\infty\frac{w(t)}{(t+x)^2}\,\dd t,
\end{align*}
with  $w(t)=\frac{\lfloor t\rfloor}{t}$. Furthermore,
\[ 
-g''(x) = 2\int_1^\infty\frac{w(t)}{(t+x)^3}\,\dd t.
 \]
All these integrals converge, and differentiation under the integral is justified locally
uniformly for $x>-1$. Here plainly, $0 \leq w(t)\leq1$ which is the only information needed to close the argument. Indeed, fixing $x > -1$, and changing variables $s = \frac{1}{t+x}$, gives
\[ 
g'(x) = \int_0^\infty v_x(s) \,\dd s, \qquad -g''(x) = 2\int_0^\infty sv_x(s) \,\dd s,
 \]
where $v_x(s) = w(\frac1s - x)\1_{s < 1/(1+x)} \in [0,1]$. A standard argument shows that for every integrable function $v\colon [0,\infty) \to [0, 1]$, we have
\[ 
\left(\int_0^\infty v(s) \,\dd s\right)^2 \leq 2\int_0^\infty sv(s) \,\dd s.
 \]
Indeed, with the left hand side fixed, moving all the mass of $v$ as far left as possible shows that the worst case is $v = \1_{[0, \alpha]}$ with $\alpha = \int_0^\infty v$. This simple moment comparison thus gives $g'(x)^2 \leq -g''(x)$, equivalently, $h'' = (\ee^g)'' = \ee^g(g'' + (g')^2) \leq 0$.
\end{proof}

\begin{proof}[Proof of Remark \ref{rem:rho}]
Thanks to the stated concavity, the tangent line at $q=\frac12$ gives
\[
 \frac\pi4-(\Gamma(1+1/p))^p
 =h(1/2)-h(1/p)
 \geq h'(1/2)\left(\frac12-\frac1p\right).
\]
Using $\psi(3/2)=2-\gamma-2\log2$, we find
\[
 h'(1/2)=\frac\pi2(2-\gamma-\log\pi),
\]
and hence
\[
 \frac\pi4-(\Gamma(1+1/p))^p
 \geq\frac\pi4(2-\gamma-\log\pi)\frac{p-2}{p}.
\]
Finally, $\varphi_p(1/2)=\exp(-(\Gamma(1+1/p))^p)$, so
$\ee^u\geq1+u$ and \eqref{eq:rho-endpoint} yield
\begin{align*}
 \rho_p
 &= \frac{\varphi_2(1/2)}{1-\varphi_2(1/2)}\cdot\left(\frac{\varphi_p(1/2)}{\varphi_2(1/2)}-1\right)\\
 &= \frac{\ee^{-\pi/4}}{1-\ee^{-\pi/4}} \cdot \left(\exp\left(\frac\pi4-(\Gamma(1+1/p))^p\right)-1\right)\\
 &\geq\frac{\ee^{-\pi/4}}{1-\ee^{-\pi/4}} \cdot
       \left(\frac\pi4-(\Gamma(1+1/p))^p\right)\\
 &\geq\frac{\pi(2-\gamma-\log\pi)}{4(\ee^{\pi/4}-1)}
       \frac{p-2}{p}.
\end{align*}
\end{proof}


\section{The Gaussian mixture regime $0 < p < 2$: Proof of Theorem \ref{thm:p<2}}

We set $\ell = n - \kk$ to be the codimension of $H$ and take $\{u_1, \dots, u_\ell\}$ to be an orthonormal basis of $H^\perp$. Denote further by $v_1, \dots, v_n \in \R^\ell$ the columns of the $\ell \times n$ matrix with rows $u_1, \dots, u_\ell$. In particular,
\[ 
\sum_{j=1}^n v_jv_j^T = I_{\ell \times \ell}.
 \]
Combining the machinery of Gaussian mixtures from \cite{ENT1} with the idea of using negative moments, the following formula for sections is obtained by the argument of \cite{NT-B1n},
\[
\frac{\vol_{\kk}\left(B_p^n \cap H\right)}{\vol_{\kk}(B_p^{\kk})} = \E\left[\left(\det\left(\sum_{j=1}^n X_jv_jv_j^\top \right)\right)^{-1/2}\right].
\]
The range $0 < p \leq 2$ is the exact regime where $\varphi_p(\sqrt{x})$ is completely monotone, \eqref{eq:phi_p}. This in turn results in the variables $\zeta_j$ admitting the Gaussian mixture representation where the i.i.d. positive random variables $X_1, \dots, X_n$ come about in the formula above. Their appropriate distribution (depending only on $p$) is normalised such that
\[
\E X_j^{-1/2} = 1.
\]
Apart from a two-variable negative moment evaluated below, their independence and this normalisation are all we shall use.
We refer to \cite{ENT1, NT-B1n} for details, as well as to Lemma 44 and the ensuing remark in \cite{NT-surv}.
For an $\ell$-element subset $S$ of $[n] = \{1,\dots, n\}$ (also referred to as an $\ell$-set), we denote
\[
X_S = \prod_{i \in S} X_i.
\]
We let $V_S$ be the $\ell \times \ell$ matrix whose columns are $\{v_i\}_{i \in S}$. Then $p_S(H^\perp) = \det(V_S)$ form the Pl\"ucker coordinates of $H^\perp$. We put
\[
D_S = \left(\det(V_S)\right)^2.
\]
Note that by the Cauchy--Binet formula, we have the following identity of multivariate polynomials  in $n$ variables $z_1, \dots, z_n$,
\[
\det\left(\sum_{j=1}^n z_jv_jv_j^\top \right) = \sum_S z_SD_S
\]
with, again, $z_S = \prod_{i \in S} z_i$, the sum being over the $\ell$-element subsets $S$ of $[n]$. In particular,
\[
\sum_S D_S = 1.
\]
We then set $z_j = X_j$, and conclude
\[ 
\frac{\vol_{\kk}\left(B_p^n \cap H\right)}{\vol_{\kk}(B_p^{\kk})} = \E\left[\left(\sum_S D_SX_S\right)^{-1/2}\right].
 \]
The Meyer--Pajor result asserts the sharp upper bound on this by $1$, which can be seen as a simple consequence of the convexity of $(\cdot)^{-1/2}$, since
\[ 
\left(\sum_S D_SX_S\right)^{-1/2} \leq \sum_S D_SX_S^{-1/2},
 \]
and the expectation over the $X_j$ of the right hand side is $\sum_S D_S = 1$. We denote for more transparent presentation
\[
\psi(t) = t^{-1/2}.
\]
We shall need the following weighted two-set estimate resulting from the multiplicativity and convexity of $\psi$, combined with its normalisation $\E\psi(X_S) = 1$.

\textbf{Claim.} For two distinct $\ell$-subsets $S, T$ of $[n]$\ and $0\leq\theta\leq1$, we have
\begin{equation}\label{eq:weighted-two-sets}
 \E\psi\big(\theta X_S+(1-\theta)X_T\big)
 \leq\big(\theta^{p/2}+(1-\theta)^{p/2}\big)^{-1/p}.
\end{equation}
\begin{proof}[Proof of the claim.]
Denoting $W = X_{S\cap T}$, $Y = X_{S \setminus T}$ and $Z = X_{T \setminus S}$, we have
\[ 
X_S = WY, \qquad X_T = WZ.
 \] 
Since $\psi$ is multiplicative, $\E\psi(W) = 1$ and $W, Y, Z$ are independent, we have
\begin{align*}
\E\psi\big(\theta X_S+(1-\theta)X_T\big)
&=\E\psi\big(\theta Y+(1-\theta)Z\big).
\end{align*}
Moreover, $Y, Z$ are independent copies of, say $P_r = X_1\cdot\ldots\cdot X_r$, $r = |S \setminus T|$, the product of $r$ i.i.d. copies of $X_1$. Thus, for fixed $\theta$ the weighted two-set correlation
$\E\psi\big(\theta X_S+(1-\theta)X_T\big)$
depends only on $r$, which we denote,
\[ 
\alpha_r(\theta) = \E\psi\big(\theta X_S+(1-\theta)X_T\big)
=\E\psi\big(\theta Y+(1-\theta)Z\big).
\]
We argue now that $\alpha_r(\theta)$ is nonincreasing in $r$. To this end, for $r \geq 2$, say $Y = X_1P$, $Z = X_1'P'$, with $X_1'$ being an independent copy of $X_1$, $P, P'$ independent copies of $P_{r-1}$, all variables independent. Writing
\begin{gather*}
\theta Y+(1-\theta)Z
=(\theta P+(1-\theta)P')(\lambda X_1+(1-\lambda)X_1'),\\
\lambda=\frac{\theta P}{\theta P+(1-\theta)P'},
\end{gather*}
we obtain,
\begin{align*}
\alpha_r(\theta)
&=\E\left[\psi\big(\theta P+(1-\theta)P'\big)
          \psi\big(\lambda X_1+(1-\lambda)X_1'\big)\right]\\
&\leq\E\left[\psi\big(\theta P+(1-\theta)P'\big)
          \big(\lambda\psi(X_1)+(1-\lambda)\psi(X_1')\big)\right]\\
&=\E\left[\psi\big(\theta P+(1-\theta)P'\big)\right]
 =\alpha_{r-1}(\theta).
\end{align*}
Consequently, $\alpha_r(\theta) \leq \alpha_1(\theta)$. Finally, using the volume section formula specialised to $n=2$ and $\kk = 1$, i.e. $H$ being a line, spanned by, say $(\sqrt{1-\theta}, \sqrt{\theta})$, so that $H^\perp$ is spanned by $(-\sqrt{\theta}, \sqrt{1-\theta})$, we get for every $0 \leq \theta \leq 1$,
\[ 
\E\left[(\theta X_1 + (1-\theta)X_2)^{-1/2}\right] = \bigg(\theta^{p/2} + (1-\theta)^{p/2}\bigg)^{-1/p}.
 \]
\end{proof}

Put 
\[
M=\max_S D_S, \qquad \kappa_p=1-2^{1/2-1/p}.
\]
If $M=1$, then $\delta(H)=0$ and there is nothing to prove. Suppose therefore that $M<1$.

We split the $\ell$-sets into two families $\mathcal{A},\mathcal{B}$ whose total weights differ by at most $M$: order the $\ell$-sets arbitrarily and let $\mathcal{A}$ be an initial segment whose total weight is closest to $\frac12$,
with $\mathcal{B}$ its complement. Since consecutive partial sums differ by at most $M$, the chosen total differs from $\frac12$ by at most $\frac M2$. Interchanging the two families if necessary so that $\mathcal{A}$ is of the smaller or equal total mass among the two, we have that this mass
\[ 
\theta = \sum_{S\in\mathcal{A}}D_S
 \]
satisfies
\[
 \frac{1-M}{2}\leq \theta \leq\frac12,
 \qquad \sum_{T\in\mathcal{B}}D_T=1-\theta.
\]
Writing
\[
 \sum_S D_SX_S
 =\sum_{\substack{S\in\mathcal{A}\\T\in\mathcal{B}}}
   \frac{D_SD_T}{\theta(1-\theta)}
   \big(\theta X_S+(1-\theta)X_T\big),
\]
we obtain by Jensen's inequality and \eqref{eq:weighted-two-sets},
\[
 \frac{\vol_\kk(B_p^n\cap H)}{\vol_\kk(B_p^\kk)}
 \leq\big(\theta^{p/2}+(1-\theta)^{p/2}\big)^{-1/p}.
\]

We use the following elementary estimate, for $0\leq\theta\leq1/2$:
\begin{equation}\label{eq:scalar-p-deficit}
 1-\big((1-\theta)^{p/2}+\theta^{p/2}\big)^{-1/p}
 \geq 2^{p/2}\kappa_p\theta^{p/2}.
\end{equation}
To see it, put $q=p/2\in(0,1)$ and $u=\theta^q$. The function
$u\mapsto(1-u^{1/q})^q$ is concave on $u\in (0,1)$. Its chord between $0$
and $2^{-q}$ gives
\[
 (1-\theta)^q\geq1-(2^q-1)\theta^q
\] for all $0 \le \theta \le 1/2$. Thus \begin{align*}
 1-\big((1-\theta)^{q}+\theta^{q}\big)^{-1/(2q)} &\ge 1-(1+(2-2^q)\theta^q)^{-1/(2q)}.
\end{align*}
The function $u\mapsto1-(1+(2-2^q)u)^{-1/(2q)}$ is also
concave, vanishes at zero, and has value $\kappa_p$ at
$u=2^{-q}$. Thus \[1-(1+(2-2^q)\theta^q)^{-1/(2q)} \ge 2^q \kappa_p \theta^q,\] proving 
\eqref{eq:scalar-p-deficit}.
Consequently,
\[
 1-\frac{\vol_\kk(B_p^n\cap H)}{\vol_\kk(B_p^\kk)}
 \geq\kappa_p(2\theta)^{p/2}
 \geq\kappa_p(1-M)^{p/2}.
\]
The rest are some cosmetics relating $1-M$ in this bound to the distance $\delta(H)$.
Recall $D_S = p_S^2$, with the $p_S = \det V_S$ denoting the Pl\"ucker coordinates of $H^\perp$ (see, for instance, Lecture 6 in \cite{Harris}). For the $\ell$-dimensional coordinate subspace $F_S = \text{span}\{e_j\}_{j \in S}$, we have
\[ 
|p_S| = \prod_{j=1}^\ell \cos(\theta_j(H^\perp, F_S)),
 \]
where $\theta_j = \theta_j(H^\perp, F_S)$ are the principal angles between $H^\perp$ and $F_S$, see \cite{Bh}. Indeed, the singular values of $V_S$ are $\cos\theta_1, \dots, \cos\theta_\ell$.
On the other hand,
\[ 
\|{\proj_{H} - \proj_{F_S^\perp}}\|_{HS}^2 = \|{\proj_{H^\perp} - \proj_{F_S}}\|_{HS}^2 = 2\sum_{j=1}^\ell \sin^2\theta_j,
 \]
thus
\[ 
\delta(H)^2 = \min_{E \in \mathcal{Z}_{n, \kk}} \|{\proj_{H} - \proj_{E}}\|_{HS}^2  \leq 2\sum_{j=1}^\ell \sin^2\theta_j,
 \]
so
\[ 
D_S = p_S^2 =  \prod_{j=1}^\ell \bigg(1-\sin^2\theta_j\bigg) \leq \exp\left(-\sum_j \sin^2\theta_j\right) \leq \exp\left(-\frac12 \delta(H)^2\right).
 \]
Consequently,
\begin{align*}
 1-\frac{\vol_\kk(B_p^n\cap H)}{\vol_\kk(B_p^\kk)}
 &\geq\kappa_p\big(1-\ee^{-\delta(H)^2/2}\big)^{p/2}\\
 &\geq\kappa_p(1-\ee^{-1/2})^{p/2}\min\{1,\delta(H)^p\}\\
 &\geq (1-\ee^{-1/2})\kappa_p\min\{1,\delta(H)^p\},
\end{align*}
where we used $1-\ee^{-t/2}\geq (1-\ee^{-1/2})\min\{1,t\}$ for $t\geq0$, and $p/2<1$. This completes the proof
of Theorem \ref{thm:p<2}.

The exponent $p$ is optimal already for lines in $\R^2$, as observed in \cite[Section~7.1.1]{CNT}.

\section{The regime $2 < p \leq \infty$: Proofs of Theorems \ref{thm:p>2-loc} and \ref{thm:p>2-glob}}

Let us fix a subspace $H$ of codimension $\ell = n - \kk$.
Choose an orthonormal basis $u_1,\dots,u_\ell$ of $H^\perp$, and let
\[
U:\R^\ell \longrightarrow H^\perp, \qquad Ux=\sum_{i=1}^\ell x_i u_i,
\]
be the corresponding isometry. Thus $U^TU= \text{Id}_{\ell \times \ell}$ and $UU^T=\proj_{H^\perp}$. We work throughout in these coordinates on $H^\perp$ and set
\[
v_j=U^Te_j\in\R^\ell, \qquad j=1,\dots,n.
\]
Equivalently, $Uv_j=\proj_{H^\perp}e_j$.
Then,
\begin{equation}\label{eq:P_H}
\text{Id}_{\ell \times \ell} = \sum_{j=1}^n v_jv_j^T, \qquad |v_j| = |{\proj_{H^\perp}e_j}|.
 \end{equation}
In particular,
\[ 
\ell = \sum_{j=1}^n |v_j|^2.
 \]
Given a subset $J \subset [n]$ of the $n$-element set $[n] = \{1, \dots, n\}$, we introduce the ``section'' functional with respect to a mixed kernel,
\[ 
\sI_{p, J}(H) = \int_H \prod_{j \in J} \varphi_p(x_j)\prod_{j \notin J} \varphi_2(x_j) \, \dd x.
 \]
In particular, $\sI_{p,[n]}(H) = \frac{\vol_\kk(B_p^n \cap H)}{\vol_\kk(B_p^\kk)}$ gives the normalised section, see \eqref{eq:MP-formula}, whilst plainly $\sI_{p, \varnothing}(H) = \sI_{2,\varnothing}(H) = 1$.

\subsection{The Vaaler-Meyer-Pajor peakedness argument and master bound}

Recalling \eqref{eq:MP-formula}, the definition of $\sI_{p, J}(H)$ is motivated by the following simple bound resulting from the peakedness $\varphi_p \succeq \varphi_2$. The following ``master'' bound is in essence the Vaaler-Meyer-Pajor argument, but applied only to a selection of the coordinates, namely to those on $J^c = [n] \setminus J$. This will be the workhorse of our proofs.

\begin{lemma}\label{lm:master}
For $2 < p \leq \infty$, the $\kk$-dimensional subspace $H$ in $\R^n$, and arbitrary subset $J$ of $[n]$, we have
\begin{equation}\label{eq:master-bound} 
\frac{\vol_\kk(B_p^n \cap H)}{\vol_\kk(B_p^\kk)}  \geq \sI_{p, J}(H).
\end{equation}
\end{lemma}

\begin{remark}
The choice $J = \varnothing$ recovers the Meyer-Pajor result, since $\sI_{p, \varnothing}(H) = \sI_{2,\varnothing}(H) = 1$.
\end{remark}

\begin{proof}[Proof of Lemma \ref{lm:master}]
Recall that if $\zeta = (\zeta_1, \dots, \zeta_n)$ is the vector with i.i.d. components with density $\varphi_p$, the Meyer-Pajor formula, \eqref{eq:MP-formula}, reads
\[ 
\frac{\vol_\kk(B_p^n \cap H)}{\vol_\kk(B_p^\kk)} = f_{\proj_{H^\perp}(\zeta)}(0)
 \]
Breaking $\zeta$ into two parts
\[ 
\zeta = \sum_{j \in J} \zeta_je_j + \sum_{j \notin J} \zeta_je_j,
 \]
we have
\[ 
U^T\zeta = \underbrace{\sum_{j \in J} \zeta_jv_j}_{S} + \underbrace{\sum_{j \notin J} \zeta_jv_j}_{R}.
 \]
The densities of $U^T\zeta$ and $\proj_{H^\perp}(\zeta)$, in their respective Euclidean spaces, agree under $U$, thus the relevant density at $0$ is given by the convolution,
\[ 
f_{\proj_{H^\perp}(\zeta)}(0) = (f_{S}\star f_R)(0).
 \]
We also stress that the vectors $S, R$ belong to $\R^\ell$, whereas the projected vector belongs to $H^\perp$, a subspace of $\R^n$.
Note that individual summands may be supported on proper subspaces (for example, $J = \varnothing$ gives $S = 0$). Following the usual convention, the convolutions are understood as convolutions of their
probability laws, and evaluation at zero refers to the density
of the resulting full sum.
We let $Z_1, Z_2, \dots$ be i.i.d. Gaussians with density $\varphi_2(x) = \ee^{-\pi x^2}$. Using peakedness and its tensorisation properties, we can swap some $\zeta_j$ for $Z_j$, resulting in
\begin{align*}
\frac{\vol_\kk(B_p^n \cap H)}{\vol_\kk(B_p^\kk)} = (f_{S}\star f_R) (0) &\geq (f_{S}\star f_{W})(0) \\
&= f_{P_{H^\perp}((\zeta_j)_{j \in J}, (Z_j)_{j \notin J})}(0) \\
&= \sI_{p,J}(H)
\end{align*}
where we have put
\[ 
W = \sum_{j \notin J} Z_jv_j
 \]
(the sums are viewed in $\R^\ell$, identified with $H^\perp$ through the isometry $U$; the random vectors are treated as supported in $H^\perp$, densities understood as against Lebesgue measure on $H^\perp$, in the nondegenerate cases).
Note that $W$ is a centred Gaussian random vector with covariance
\[ 
(\E Z_1^2)\sum_{j \notin J} v_jv_j^T = \frac{1}{2\pi}\sum_{j \notin J} v_jv_j^T.
 \]
\end{proof}

\subsection{A common estimate: partial Gaussianisation}

To make the master bound more amenable to explicit calculations, we record a further bound obtained by a simple use of Jensen's inequality applied to the Gaussian part.

\begin{lemma}\label{lm:Gaussianisation}
Let $2 < p \leq \infty$, $c_p = 2\pi\sigma_p^2$. Recall that
\[
 \sigma_p^2=\E\zeta_1^2
 =\frac{\Gamma(1+3/p)}{12(\Gamma(1+1/p))^3},
 \qquad \sigma_\infty^2=\frac1{12}.
\]
For the vectors $v_j \in \R^\ell$ and subset $J \subset [n]$, put
\[ 
B = \sum_{j\in J} v_jv_j^T.
 \]
If its operator norm satisfies $\|B\| < 1$ and $\lambda_1, \dots, \lambda_\ell$ are its eigenvalues, then
\[ 
\log \sI_{p, J}(H) \geq \frac{1}{2}\sum_{i=1}^\ell \left(-\log(1-\lambda_i) - c_p\frac{\lambda_i}{1-\lambda_i}\right).
 \]
\end{lemma}
\begin{proof}
In addition to implementing the notation from the previous section, namely $S =\sum_{j \in J} \zeta_jv_j$, $W = \sum_{j \notin J} Z_jv_j$, we introduce the matrix
\[ 
A = \text{Id}_{\ell \times \ell} - B = \sum_{j \notin J} v_jv_j^T
 \]
so that $W$ is centred Gaussian with covariance $\frac{1}{2\pi}A$. As in the derivation above, viewing $\sI_{p,J}(H)$ as the density at $0$ of the vector  $((\zeta_j)_{j \in J}, (Z_j)_{j \notin J})$ projected onto $H^\perp$ and writing it as a convolution, we have
\[ 
\sI_{p,J}(H) = \E f_W(S) = (\det A)^{-1/2}\E \exp(-\pi \scal{A^{-1}S}{S}).
 \]
Using Jensen's inequality and evaluating the expectation of the quadratic form (recall $\sigma_p^2 = \E \zeta_j^2$), we get
\[ 
\E \exp(-\pi \scal{A^{-1}S}{S}) \geq \exp\left(-\pi\E\scal{A^{-1}S}{S}\right) = \exp\left(-\pi\sigma_p^2\textrm{tr}(A^{-1}B)\right).
 \]
Taking the logarithm gives the desired estimate after rewriting $\det A = \prod (1-\lambda_j)$ and $\textrm{tr}(A^{-1}B) = \sum \frac{\lambda_j}{1-\lambda_j}$ in terms of the eigenvalues $\lambda_j$ of $B$ ($A = \text{Id}-B$ is invertible and the eigenvalues of $A$ are $1 - \lambda_j$).
\end{proof}

\subsection{Local analysis and the proof of Theorem \ref{thm:p>2-loc}}

For convenience, suppose that $\delta(H)$ is attained by the canonical subspace supported on the last $\kk$ coordinates, or, equivalently
\[ 
\delta(H) = \|{\proj_{H^\perp} - \proj_{F_0}}\|_{HS}, \qquad F_0 = \text{span}\{e_1, \dots, e_{\ell}\}
 \]
 (after reshuffling the indices, if need be). 
Then
\begin{align*}
\delta(H)^2 = \|{\proj_{H^\perp} - \proj_{F_0}}\|_{HS}^2 = 2\ell - 2\text{tr}(\proj_{H^\perp}\proj_{F_0}),
 \end{align*}
whereas
\begin{align*}
\text{tr}(\proj_{H^\perp}\proj_{F_0}) &= \sum_{j=1}^n \scal{\proj_{H^\perp}\proj_{F_0}e_j}{e_j} = \sum_{j=1}^\ell \scal{\proj_{H^\perp}e_j}{e_j} = \\
&= \sum_{j=1}^\ell |{\proj_{H^\perp}}e_j|^2 = \sum_{j=1}^\ell |v_j|^2.
 \end{align*}
Thus,
\begin{equation}\label{eq:delta-vj}
\delta(H)^2 = 2\sum_{j > \ell} |v_j|^2
 \end{equation}
(the mass of the frame $\{v_j\}$ ``spilling out''). 
With this handy expression for the distance from the coordinate extremisers, we move on to deriving a correction term. The idea is to apply the master bound to a portion of the coordinates spilling out, that is we combine Lemmas \ref{lm:master} and \ref{lm:Gaussianisation} applied to
\[
J= \{\ell+1, \dots, n\}
\]
(at the coordinate extremiser $H = F_0^\perp$, choosing $u_j = e_j$ for $j \leq \ell$, one has $v_j = e_j$, $j \leq \ell$ and $v_j = 0$, $j > \ell$, so that $S=0$, $R$ and $W$ have the same value of the density at zero and the argument is tight; retaining $S$ in Lemma \ref{lm:Gaussianisation} leads to a quadratic expression, amenable to explicit calculations of the deficit retained in the spill part). 
The rest are calculations. We let
\[ 
\varepsilon = \sum_{j \in J} |v_j|^2 = \frac12\delta(H)^2
 \]
and, with hindsight assume that $\varepsilon < \frac{1}{2}\frac{6-\pi}{6}\frac{p-2}{p}$.
In the notation of Lemma \ref{lm:Gaussianisation}, $B = \sum_{j \in J} v_jv_j^T$ has eigenvalues $\lambda_1, \dots, \lambda_\ell$ and so $\varepsilon = \textrm{tr}(B) = \sum \lambda_j$; in particular, $\lambda_j \leq \varepsilon$. We obtain
\begin{align*}
\frac{\vol_\kk(B_p^n \cap H)}{\vol_\kk(B_p^\kk)} \geq \sI_{p,J}(H) &\geq \exp\left\{\frac12\sum_{j=1}^\ell \left(-\log(1-\lambda_j) - c_p\frac{\lambda_j}{1-\lambda_j}\right)\right\} \\
&\geq \exp\left\{\frac12\sum_{j=1}^\ell \left(\lambda_j - c_p\frac{\lambda_j}{1-\varepsilon}\right)\right\} \\
&= \exp\left\{\frac{\varepsilon}{2}\left(1-\frac{c_p}{1-\varepsilon}\right)\right\}
 \end{align*}
Moreover, provided that
\[ 
\varepsilon \leq \frac{1-c_p}{2}
\]
we further get
\[ 
1-\frac{c_p}{1-\varepsilon} = \frac{1}{1-\varepsilon}(1-c_p - \varepsilon) \geq 1-c_p - \varepsilon \geq \frac{1-c_p}{2}.
 \]
Consequently, using $\ee^u \geq 1+u$, we arrive at
\[ 
\frac{\vol_\kk(B_p^n \cap H)}{\vol_\kk(B_p^\kk)} \geq 1 + \frac{1-c_p}{4}\varepsilon = 1 + \frac{1-c_p}{8}\delta(H)^2.
 \]
In order to obtain the simplified coefficients from the statement of the theorem, we invoke technical Lemma \ref{lm:const-cp}. Indeed, $\frac{1-c_p}{8} \geq \frac{6-\pi}{48}\frac{p-2}{p}$ and since $\varepsilon = \frac12\delta(H)^2$, the stated $\delta(H) \leq \sqrt{(1-\pi/6)\frac{p-2}{p}}$ implies the just requested $\varepsilon \leq \frac{1-c_p}{2}$.\qedhere

\subsection{Global analysis and the proof of Theorem \ref{thm:p>2-glob}}

The argument comprises two main steps. The main distinction from the local analysis is that now we ought to account for subspaces $H$ with significant spillage of mass outside the pivotal coordinates.

First, we deal with the cube case solely by means of the master bound (with further tweaks devised to handle different profiles of the vectors $v_j$, in other words, different ``shapes'' of subspaces $H$). Second, the general case $2 < p < \infty$ is essentially derived from the cube case thanks to an elementary observation that the $p$-generalised Gaussian density $\varphi_p$ is more peaked than an appropriate mixture of a Gaussian and uniform (Lemma \ref{lm:peaked-mix}). The resulting master bound comes in an averaged form, but the hypotheses of the cube estimates pass to subsets and their linear gains are preserved under averaging.

\subsubsection{Cube case $p = \infty$}

As before, we assume that the closest subspace to $H^\perp$ is the one spanned by the first $\ell$ standard basis vectors. The case $\ell = 0$ is trivial, so we assume $\ell \geq 1$. 

We shall repeatedly use the following by-product of master bound \eqref{eq:master-bound} from Lemma \ref{lm:master}, which provides estimates conveniently crafted for the ensuing calculations, depending on whether the retained coordinates from the set $J$ feature short or long vectors.

\begin{lemma}\label{lm:master-cube-global}
Let $J$ be a subset of the $n$-element set $[n]$. Then
\begin{enumerate}[(i)]
\item $\sI_{\infty, J}(H) \geq \exp\left(\frac{1}{6}\sum_{j \in J} |v_j|^2\right)$, provided that $\sum_{j \in J} |v_j|^2 \leq \frac12$,

\item $\sI_{\infty, J}(H) \geq \exp\left(\frac{1}{12}\sum_{j \in J} (1-|v_j|^2)\right)$, provided that  $|v_j|^2 \geq \frac12$, for all $j \in J$.
\end{enumerate}
\end{lemma}

\begin{proof}
Part (i) is just a linearisation of the Gaussian estimate from Lemma \ref{lm:Gaussianisation}.
Indeed, recall that when $p = \infty$, we have $c_\infty = \frac{\pi}{6}$, and Lemma \ref{lm:Gaussianisation} gives
\[ 
\log \sI_{\infty, J}(H) \geq -\frac12\sum_{i =1}^\ell h(\lambda_i)
 \]
with
\[ 
h(t) = \log(1-t) + \frac{\pi}{6}\frac{t}{1-t}.
 \]
The eigenvalues $\lambda_i$ sum up to $\sum_{j \in J} |v_j|^2$, so in particular they are each at most $\frac12$. Function $h$ is strictly convex on $[0,1)$, since $h''(t) = \frac{t-1+\pi/3}{(1-t)^3}$. Bounding $h$ by its chord on $[0, \frac12]$ thus gives
\[ 
h(t) \leq 2h(1/2)t = 2\left(\frac{\pi}{6}-\log 2\right)t \leq -\frac{t}{3}.
 \]
Plugging this bound back finishes the proof.

For (ii), we first note that using peakedness $\varphi_\infty \succeq \varphi_4$ and its tensorisation property, exactly as in the proof of Lemma \ref{lm:master}, we get
\[ 
\sI_{\infty, J}(H) = \int_H \prod_{j \in J} \varphi_\infty(x_j)\prod_{j \notin J} \varphi_2(x_j) \, \dd x \geq \int_H \prod_{j \in J} \varphi_4(x_j)\prod_{j \notin J} \varphi_2(x_j) \, \dd x = \sI_{4, J}(H).
 \]
Let $Z_1, \dots, Z_n$ be i.i.d. Gaussians with density $\varphi_2$ and $G = P_H(Z)$. Then $G$ is Gaussian on $H$ with density $\exp(-\pi|x|^2)$, hence
\[ 
\sI_{4, J}(H) = \int_H \prod_{j\in J} \frac{\varphi_4(x_j)}{\varphi_2(x_j)} \exp(-\pi|x|^2) \, \dd x = \E\exp\left\{\sum_{j\in J} (\pi G_j^2 - \beta_4 G_j^4)\right\}.
 \]
Since $G_j = \scal{P_He_j}{Z}$, we find
\[ 
\E G_j^2 = \frac{1}{2\pi}|P_He_j|^2 = \frac{1-|v_j|^2}{2\pi}, \qquad \E G_j^4 = 3\left(\frac{1-|v_j|^2}{2\pi}\right)^2.
 \]
Jensen's inequality yields
\[ 
\log \sI_{4, J}(H) \geq \sum_{j\in J} \left(\frac{1-|v_j|^2}{2} - \frac{3\beta_4}{4\pi^2}(1-|v_j|^2)^2\right) \geq  \frac12\sum_{j\in J} (1-|v_j|^2)\left(1 - \frac{3\beta_4}{4\pi^2}\right),
 \]
where we have used $1-|v_j|^2 \leq \frac12$, for each $j \in J$. We have $\beta_4 = 16\Gamma(\frac54)^4$, and we check numerically for the resulting constant  that $\frac{1}{2}(1 - \frac{3\beta_4}{4\pi^2}) = 0.089... > \frac{1}{12}$.
\end{proof}

We proceed with the proof of \eqref{eq:glob} in the cube case. We consider the set $L$ of indices carrying \emph{long} vectors,
\[ 
L = \{j \in [n], \ |v_j|^2 \geq 1/2\}.
 \]
The argument differs depending on how much mass is retained on the remaining coordinates. Recall $\ell = \sum_{j=1}^n |v_j|^2$.

\emph{Case 1: $\sum_{j \notin L} |v_j|^2 \geq \frac14$.} Here, we can find a subset $J \subset L^c$ with a balanced sum
\[ 
\frac{1}{4} \leq \sum_{j \in J} |v_j|^2 \leq \frac{1}{2}.
 \]
Indeed, if there is one index $j_0 \in L^c$ with $|v_{j_0}|^2 \geq \frac14$, we take  $J = \{j_0\}$ and the upper bound holds by the definition of $L$. Otherwise, we keep adding terms until their sum first reaches at least $\frac14$, and then the sum must be smaller than $\frac12$ (because each term contributes less than $\frac14$). Applying to this set $J$ consecutively master bound \eqref{eq:master-bound} and Lemma \ref{lm:master-cube-global}, (i), we obtain
\[ 
\frac{\vol_{\kk}\left(B_\infty^n \cap H\right)}{\vol_{\kk}(B_\infty^{\kk})}  \geq \sI_{\infty, J}(H) \geq \ee^{1/24}.
 \]

\emph{Case 2: $\sum_{j \notin L} |v_j|^2 < \frac14$.} Note that
\[ 
|L|-\ell = \sum_{j \in L} (1-|v_j|^2) + \sum_{j \in L} |v_j|^2 - \ell = \sum_{j \in L} (1-|v_j|^2) - \sum_{j \notin L} |v_j|^2.
 \]
In particular, in this case, necessarily, $|L| \geq \ell$ (the right hand side is greater than $0 - \frac14 = -\frac14$, and the left hand side is an integer).

\emph{Case 2a.} If $|L| > \ell$, then the same identity shows that
\[ 
\sum_{j \in L} (1-|v_j|^2) \geq 1
 \]
(as its left hand side is then at least $1$). Thus the choice $J = L$ allows to combine the master bound with Lemma \ref{lm:master-cube-global} (ii), to yield
\[ 
\frac{\vol_{\kk}\left(B_\infty^n \cap H\right)}{\vol_{\kk}(B_\infty^{\kk})}  \geq \sI_{\infty, J}(H) \geq \ee^{1/12}.
 \]

\emph{Case 2b.} It remains to consider the case when $|L| = \ell$. Suppose, after reshuffling if need be, that $|v_1| \geq \dots \geq |v_n|$. Thus, 
\[ 
|v_1|^2 \geq \dots \geq |v_\ell|^2 \geq \frac12 > |v_{\ell+1}|^2 \geq \dots \geq |v_n|^2
 \]
(the $\ell$ longest vectors are precisely those with $|v_j|^2 \geq \frac12$). 
Consequently, the nearest coordinate subspace to $H^\perp$ is $F_0 = \text{span}\{e_1, \dots, e_\ell\}$. Indeed, if $F_S=\text{span}\{e_j:j\in S\}$ for a subset $S$ in $[n]$ of size $\ell$, then
\begin{align*}
 \|{\proj_{H^\perp}-\proj_{F_S}}\|_{HS}^2
 &=2\ell-2\text{tr}(\proj_{H^\perp}\proj_{F_S})\\
 &=2\ell-2\sum_{j\in S}|{\proj_{H^\perp}}e_j|^2
 =2\ell-2\sum_{j\in S}|v_j|^2.
\end{align*}
This is minimised by $S=L$. Consequently, using $\sum_j|v_j|^2=\ell$, we obtain
\[
 \delta(H)^2
 =\|{\proj_{H^\perp}-\proj_{F_L}}\|_{HS}^2
 =2\ell-2\sum_{j\in L}|v_j|^2
 =2\sum_{j\notin L}|v_j|^2.
\]
To finish the proof in this case, it suffices to apply Lemma \ref{lm:master-cube-global} (i) with $J = L^c$, which gives
\[ 
\frac{\vol_{\kk}\left(B_\infty^n \cap H\right)}{\vol_{\kk}(B_\infty^{\kk})}  \geq \sI_{\infty, J}(H) \geq \exp\left\{\frac{1}{6}\sum_{j \in J} |v_j|^2\right\} = \exp\left\{\frac{1}{12}\delta(H)^2\right\}.
 \]

Combining the three cases and using $\ee^u\geq1+u$, we obtain
\[
 \frac{\vol_\kk(B_\infty^n\cap H)}{\vol_\kk(B_\infty^\kk)}
 \geq 1+\frac1{24}\min\{1,\delta(H)^2\},
\]
which proves the cube case.

\subsubsection{General case $2 < p < \infty$.}

Fix $2 < p < \infty$, let $\rho = \rho_p$ be as in Lemma \ref{lm:peaked-mix}, so that we have the peakedness
\[ 
\varphi_p \succeq (1-\rho)\varphi_2 + \rho \varphi_\infty.
 \]
Fix a set $J$ in $[n]$. The tensorisation property of peakedness via the convolution identity as in the proof of master bound in Lemma \ref{lm:master} yields
\begin{align*}
\frac{\vol_{\kk}\left(B_p^n \cap H\right)}{\vol_{\kk}(B_p^{\kk})}  \geq  \sI_{p, J}(H) &=  \int_H \prod_{j\in J} \varphi_p(x_j)\prod_{j \notin J} \varphi_2(x_j) \, \dd x \\
&\geq \int_H \prod_{j\in J} \Big((1-\rho)\varphi_2(x_j) + \rho \varphi_\infty(x_j)\Big)\prod_{j \notin J} \varphi_2(x_j) \, \dd x
 \end{align*}
There is a nuanced point to clarify here: whilst the $\rho$-mixture density need not be log-concave, the tensorisation-peakedness argument is still valid. To see that, suppose $\varphi_p(x_j)$ have already been swapped for the mixtures for some indices $j \in J$, and to swap yet another index $i \in J$, expand all the other terms in the product, resulting in the weighted sum of products of $\varphi_p$, $\varphi_2$ and $\varphi_\infty$, which are all even log-concave, so the usual convolution argument can be carried out -- peakedness compares the integrals against $\varphi_p(x_i)$ and the target mixture $(1-\rho)\varphi_2(x_i) + \rho \varphi_\infty(x_i)$ kept intact. Summing back to the product form establishes the replacement. 

Observe that the right hand side of the bound above can be compactly rewritten and thought of as the expectation over random subsets $T$ of $J$, where each element of $J$ is retained independently with probability $\rho$,
\[ 
\int_H \prod_{j\in J} \Big((1-\rho)\varphi_2(x_j) + \rho \varphi_\infty(x_j)\Big)\prod_{j \notin J} \varphi_2(x_j) \, \dd x = \E_{T \subset J} \sI_{\infty, T}(H).
 \]
Consequently, to sum up,
\[ 
\frac{\vol_{\kk}\left(B_p^n \cap H\right)}{\vol_{\kk}(B_p^{\kk})}  \geq \E_{T \subset J} \sI_{\infty, T}(H).
 \]

As in the proof for the cube case, we now consider the set $L$ corresponding to long vectors and break the analysis into the same cases (entirely determined by $L$). The selection of a good set $J$ is then made in each case. The subtlety is that in order to seamlessly use the averaged bound over \emph{all} subsets $T$ of $J$, we linearise the previous bounds, of course using $\ee^{u} \geq 1 + u$. The main point is that the assumptions on set $J$ in Lemma \ref{lm:master-cube-global} carry over to all its subsets. In Case 1, when Lemma \ref{lm:master-cube-global} (i) is invoked, we thus obtain
\begin{align*}
\E_{T \subset J} \sI_{\infty, T}(H) &\geq \E_{T \subset J} \left[\exp\left(\frac16\sum_{j \in T}|v_j|^2\right)\right] \\
&\geq \E_{T \subset J} \left[1 + \frac16\sum_{j \in T}|v_j|^2\right] \\
&= 1 + \frac{\rho}{6}\sum_{j \in J} |v_j|^2 \geq 1+\frac{\rho}{24}.
 \end{align*}
By the same token, Case 2a invoking Lemma \ref{lm:master-cube-global} (ii) yields the estimate
\begin{align*}
\E_{T \subset J} \sI_{\infty, T}(H) &\geq \E_{T \subset J} \left[\exp\left(\frac{1}{12}\sum_{j \in T}(1-|v_j|^2)\right)\right] \\
&\geq \E_{T \subset J} \left[1 + \frac{1}{12}\sum_{j \in T}(1-|v_j|^2)\right] \\
&= 1 + \frac{\rho}{12}\sum_{j \in J} (1-|v_j|^2) \geq 1+\frac{\rho}{12}.
\end{align*}
Finally, Case 2b leads to
\[ 
\E_{T \subset J} \sI_{\infty, T}(H) \geq 1 + \frac{\rho}{12}\delta(H)^2.
 \]

Thus, in every case,
\[
 \frac{\vol_\kk(B_p^n\cap H)}{\vol_\kk(B_p^\kk)}
 \geq1+\frac{\rho_p}{24}\min\{1,\delta(H)^2\}.
\]
Remark \ref{rem:rho} gives $\rho = \rho_p \geq \frac{1}{6}\frac{p-2}{p}$ which gives the statement with the simplified values of the resulting constants. This finishes the proof.

\paragraph{AI Statement.}

The starting point of this work was a complete proof of stability for Vaaler's inequality obtained by the first author (2024). We subsequently extended the results to $\ell_p$-balls. ChatGPT (OpenAI) was used to help simplify the arguments, proofread the manuscript and organise the bibliography.

\end{document}